\documentclass{article}

\usepackage{arxiv}
\renewcommand{\headeright}{}

\usepackage[utf8]{inputenc}
\usepackage[T1]{fontenc}
\usepackage{hyperref}
\usepackage{url}
\usepackage{booktabs}
\usepackage{amsfonts}
\usepackage{amsmath}
\usepackage{amsthm}
\usepackage{amssymb}
\usepackage[citation-order]{amsrefs}
\usepackage{etoolbox}
\usepackage{iftex}

\makeatletter

\ifpdf\else
  \let\@toptitlebar\@empty
  \let\@bottomtitlebar\@empty
\fi

\catcode`\'=11
\patchcmd{\xref@check@ab}
  {\@nx\reset@nth@property\@nx#1\the\series@index}
  {\@nx\reset@nth@property\@nx#1{\the\series@index}}
  {}{\PackageError{template}{Could not apply amsrefs author-index fix}{Check the installed amsrefs version.}}
\pretocmd{\reset@scan@a}{\@temptokenb{#2}}
  {}{\PackageError{template}{Could not apply rkeyval property fix}{Check the installed rkeyval version.}}
\catcode`\'=12

\makeatother

\usepackage{nicefrac}
\usepackage{microtype}
\usepackage{lipsum}
\usepackage{graphicx}
\usepackage{bm}
\usepackage{doi}
\usepackage{braket}
\usepackage{siunitx}

\title{Compressed coupled-cluster representation for antisymmetric functions}
\author{%
  Fabian Faulstich\textsuperscript{1,2}\qquad
  Yuehaw Khoo\textsuperscript{3}\qquad
  Jifeng Luo\textsuperscript{1}\\[0.6em]
  \normalfont\small\textsuperscript{1}Department of Mathematical Sciences, Rensselaer Polytechnic Institute, Troy, NY, USA\\
  \normalfont\small\textsuperscript{2}Department of Chemistry and Chemical Biology, Rensselaer Polytechnic Institute, Troy, NY, USA\\
  \normalfont\small\textsuperscript{3}Department of Statistics, University of Chicago, Chicago, IL, USA%
}

\hypersetup{
pdftitle={Compressed coupled-cluster representation for antisymmetric functions},
pdfsubject={math.NA, physics.chem-ph},
pdfauthor={Fabian Faulstich, Yuehaw Khoo, Jifeng Luo},
pdfkeywords={Approximation of antisymmetric functions, Exponential parametrization, Coupled-cluster methods, Randomized sketching, Low-rank tensor factorization},
}

\begin{document}
\maketitle

\begin{abstract}
Constructing compact representations of high-dimensional functions is a central problem in applied mathematics. We study the approximation of antisymmetric functions arising in quantum many-body problems using the coupled-cluster exponential ansatz. Truncating this parametrization defines a nonlinear approximation class, within which cluster analysis selects parameters by interpolating low-order coefficients. We instead formulate parameter selection as a weighted nonlinear least-squares problem that incorporates higher-order coefficient information. Randomized sampling and low-rank tensor factorization may further reduce the number of residuals and the dimension of the parameter space for large systems, respectively. Numerical experiments demonstrate reductions in the weighted coefficient error relative to interpolation and quantify the dependence of the approximation accuracy on the sampling ratio and tensor rank. We further illustrate the method through repeated projection onto the compressed approximation class during imaginary-time evolution.
\end{abstract}


\section{Introduction}

The numerical representation of high-dimensional functions remains a central challenge in applied mathematics. This difficulty is especially pronounced in electronic structure problems, where the target functions are antisymmetric multivariate functions, whose natural finite-dimensional approximation spaces are exterior powers of an underlying generating space~\cite{yserentant2010regularity}. Their dimensions grow combinatorially with both the number of variables and the dimension of that generating space, making a direct coefficient representation prohibitively expensive even for moderately sized problems. This motivates the search for structured nonlinear parametrizations that can capture relevant functions using substantially fewer degrees of freedom. 

The mathematical framework can be summarized as follows: let $V$ be a $K$-dimensional real inner-product space. Its $N$-th exterior power, $\bigwedge^N V$, is the space of alternating tensors of degree $N$ and has dimension $\binom{K}{N}$. It is the degree-$N$ component of the Grassmann algebra $\bigwedge V=\bigoplus_{r=0}^K\bigwedge^r V$. When $V$ is a finite-dimensional space of functions, $\bigwedge^N V$ gives a corresponding space of antisymmetric functions of $N$ variables. A general element requires $\binom{K}{N}$ coefficients in an exterior-product basis, making direct coordinate representations prohibitive as the dimensions increase. The resulting approximation problem is to exploit structure in the target while preserving antisymmetry~\cite{griebel2007sparse,beylkin2008approximating,kovac2017structure,hackbusch2018representation,HanEtAl2022UniversalApproximation}.

Structured tensor formats address this high-dimensional approximation by restricting coefficient arrays to nonlinear classes with fewer parameters. One of the most successful parametrizations is the coupled-cluster ansatz, which originated in quantum many-body theory and has become a standard approximation framework in electronic structure calculations~\cites{vcivzek1966correlation}. Given an orthonormal basis $\phi_1,\ldots,\phi_K$ of $V$ and the {\it reference element} $\phi_0=\phi_1\wedge\cdots\wedge\phi_N$, the parametrization has the form
\[
    w(\bm t)=\exp\bigl(T(\bm t)\bigr)\phi_0,
    \qquad T(\bm t)=\sum_\mu t_\mu X_\mu,
\]
where the $X_\mu$ are commuting nilpotent endomorphisms of $\bigwedge^N V$ that replace specified reference basis factors by complementary ones~\cite{schneider2009analysis}. Their algebra is nilpotent, so the exponential terminates and $w$ is a polynomial map~\cite{faulstich2024coupled}. Restricting the allowed replacements reduces the parameter dimension while retaining coordinates generated by products of the selected operators.

The coordinates relative to $\phi_0$ are grouped by the number of basis factors replaced. This grouping leaves the exterior degree $N$ unchanged. With all replacements allowed, the exponential parametrization is invertible on the affine hyperplane where the reference coordinate equals one~\cites{faulstich2024coupled,faulstich2025algebraic}. A target with a nonzero reference coordinate can always be scaled to lie in this hyperplane. Restricting $T$ to replacements of at most $p$ factors gives a lower-dimensional polynomial image, the truncated exponential manifold. The full inverse is obtained from a finite logarithmic expansion. Retaining its parameters through order $p$ reproduces the corresponding coordinate blocks exactly, but fixes the remaining coordinates through the polynomial map. This algebraic construction, called {\it cluster analysis} in CC theory~\cite{shavitt2009many,lehtola2017cluster}, is therefore an interpolation rule. It need not minimize the error across the coordinate blocks used to assess the approximation.

Existing mathematical work on CC includes error analysis for the nonlinear equations obtained by projecting an eigenvalue problem, with existence, local uniqueness, and quasi-optimality results under suitable assumptions~\cite{schneider2009analysis,rohwedder2013continuous,rohwedder2013error,laestadius2018analysis,laestadius2019formalism,faulstich2019analysis,csirik2023coupled,csirik2023coupled2,hassan2023analysis,hassan2023analysis2,faulstich2019numerical,faulstich2023diagnostic}; see also the review~\cite{faulstich2024recent}. Algebraic studies characterize the exponential map and the images associated with parameter truncation~\cites{faulstich2024coupled,faulstich2025algebraic,faulstich2026coupled,faulstich2026algebraic,sverrisdottir2024exploring,sverrisdottir2026algebraic,borovik2025degree,faulstich2023homotopy}. Related geometric approaches have investigated distances between truncated coupled-cluster representations and full configuration interaction wave functions~\cite{aoto2022geometric,ganyecz2025assessing}. Our computational question concerns approximation within these images:
\begin{center}
Given a prescribed target, how should the retained parameters be chosen, and how much target information is needed to obtain an accurate fit?    
\end{center}

We formulate parameter selection as a weighted nonlinear least-squares problem. Allowing errors in the interpolated coordinates can reduce errors elsewhere in the representation. To make this computation numerically tractable, the proposed objective uses selected coordinate blocks with weights that account for their different magnitudes. It thus measures a specified coefficient error rather than the full unweighted norm on $\bigwedge^N V$. The distinction between the approximation class and the metric is essential: restricting the polynomial map controls which vectors can be represented, while choosing the residual blocks and weights controls which discrepancies are penalized.

The fitting problem has two potentially large dimensions: the number of residual coordinates and the number of adjustable parameters. We reduce the first by randomized coordinate sampling, following the general approach of sketched least squares~\cite{woodruff2014sketching}. Selected blocks are evaluated in full, and larger blocks are sampled with weights that give an (optionally) unbiased objective at each fixed parameter vector. This reduces the coefficient information used in each fitting iteration. The approximation quality of a fitted solution depends additionally on the sample and on the numerical optimization; unbiasedness alone does not guarantee that quality. For error bounds in empirical nonlinear least squares, see~\cites{eigel2022empirical,trunschke2022local}.

To reduce the parameter dimension, we exploit the tensor structure of the coefficients in $T$. Parameters associated with replacing two basis factors form a fourth-order tensor, antisymmetric within each pair of reference and complementary indices. Low-rank factorizations of this tensor have been developed in rank-reduced CC and tensor hypercontraction methods~\cites{kinoshita2003singular,schutski2017tensor,parrish2019rank,hohenstein2022rank,pierce2021robust,pierce2025using,pierce2025toward,pimpel2026tensor}. Other approaches use tensor parametrizations of higher excitations~\cite{bergeron2020energy} or select a sparse set of amplitudes using configuration interaction~\cite{cho2026selected}. We use a low-rank factorization of the doubles tensor to restrict the parameter space. For large systems, the outer factors can be constructed in advance and held fixed, so that only a core matrix is fitted~\cites{kinoshita2003singular,parrish2019rank,hohenstein2022rank}. For the small-scale experiments reported here, the factors and the core matrix are optimized jointly.

Our numerical experiments address three questions: (1) whether least-squares fitting improves on algebraic interpolation, (2) how much of that improvement survives sampling and tensor compression, and (3) how the reduced fits behave when applied repeatedly to changing targets~\cite{beck2026regularity,beck2026extrapolation}. Synthetic examples vary the operator terms excluded by the truncation. Electronic-structure examples supply structured target tensors and an application in which a linear evolution step is followed by nonlinear approximation. The results show improvements in the reported coefficient error, together with target-dependent sensitivity to both reductions. Section~\ref{sec:cc-theory} defines the polynomial parametrization, the sampled fitting problem, and introduces parameter compression, and Section~\ref{sec:results} presents the experiments.

\section{Truncated exponential representations and sampled least-squares fitting}
\label{sec:cc-theory}

We begin by briefly recalling the coupled-cluster parametrization as a nonlinear representation of vectors in a finite-dimensional Hilbert space. A detailed account of the underlying structures and notation can be found
in~\cite{laestadius2019formalism,faulstich2024augmented}.

Given a set of functions $\{\ket{\phi_q} \}_{q =1}^K\subset L^{2}(\mathbb{R}^3)$, we define the finite-dimensional Hilbert space of $N$-variate anti-symmetric functions 
\begin{equation}
\mathcal{H}^{(N)} = \bigwedge^N {\rm span}\{\ket{\phi_1},\ldots,\ket{\phi_K}\} \subset L^2\left((\mathbb{R}^3)^N\right).
\end{equation}
For $N < K$, let $\ket{\phi_0} = \tfrac{1}{\sqrt{N!}}\ket{\phi_1}\wedge ... \wedge \ket{\phi_N} \in\mathcal{H}^{(N)}$ be a normalized reference vector. Associated with $\ket{\phi_0}$ is a family of excitation matrices $\{X_\mu\}_{\mu\in\mathcal{I}} \subset \mathbb{R}^{(|\mathcal{I}|+1) \times (|\mathcal{I}|+1)}$, indexed by multi-indices 
\begin{equation}
\mu\in\mathcal{I} = 
\left\lbrace
\mu = {a_1,...,a_r\choose i_1,...,i_r}~:~ 1\leq i_s \leq N,\;N+1 \leq a_s \leq K,~{\rm for}~1\leq r \leq N
\right\rbrace,
\end{equation} such that 
\begin{equation} 
    \ket{\phi_\mu}=X_\mu\ket{\phi_0}. 
\end{equation} 
The reference vector $\ket{\phi_0}$ is cyclic for the operator family $\{I\}\cup\{X_\mu\}_{\mu\in\mathcal{I}}$, and its orbit 
\begin{equation} 
    \{\ket{\phi_0}\} \cup \left\{ X_\mu\ket{\phi_0} : \mu\in\mathcal{I} \right\} 
\end{equation} 
forms an orthonormal basis of $\mathcal{H}^{(N)}$. The integer $|\mu|$ denotes
the excitation rank of $X_\mu$. Next, we recall the definition of the cluster matrix as the map
\begin{equation}
    T:\mathbb{R}^{|\mathcal{I}|} \to \mathbb{R}^{(|\mathcal{I}|+1) \times (|\mathcal{I}|+1)} ~;~\bm{t} \mapsto \sum_{\mu\in\mathcal{I}}t_\mu X_\mu.
    \label{eq:cluster-matrix}
\end{equation}
The coupled-cluster parametrization is the exponential map
\begin{equation}
    \ket{w(\bm{t})}
    =
    \exp\!\left(T(\bm{t})\right)\ket{\phi_0}.
    \label{eq:cc-parametrization}
\end{equation}
Because the excitation algebra is nilpotent~\cite{faulstich2024coupled}, the exponential in Eq.~\eqref{eq:cc-parametrization} is a finite polynomial in the amplitudes. When all excitation ranks are retained, this parametrization defines a one-to-one correspondence between cluster amplitudes and intermediate-normalized vectors, i.e., $\braket{\phi_0|w}=1$.

To obtain a reduced representation, we restrict the cluster matrix to excitations of rank at most $p$, i.e.,
\begin{equation}
    T_{\leq p}(\bm{t})
    =
    \sum_{\substack{\mu\in\mathcal{I}\\|\mu|\leq p}}
    t_\mu X_\mu.
    \label{eq:truncated-cluster-matrix}
\end{equation}
The corresponding truncated exponential manifold is
\begin{equation}
    \mathcal{M}_p
    =
    \left\{
        \exp(T_{\leq p}(\bm{t}))\ket{\phi_0}
        :
        \bm{t}\in\mathbb{R}^{|\mathcal{I}_p|}
    \right\},
    \label{eq:truncated-exponential-manifold}
\end{equation}
where $\mathcal I_p=\{\mu\in\mathcal I:|\mu|\le p\}$ is the index set $\mathcal{I}$ restricted to rank at most $p$.
Although $T_{\leq p}(\bm{t})$ contains only amplitudes of rank at most $p$, its exponential generally contains coefficient components of all higher ranks~\cite{faulstich2024coupled}. Given an intermediate-normalized target vector
\begin{equation}
    \ket{w_\star}
    =
    \ket{\phi_0}
    +
    \sum_{\mu\in\mathcal{I}}
    c_\mu\ket{\phi_\mu},
    \label{eq:target-expansion}
\end{equation}
we seek amplitudes for which $\exp(T_{\leq p}(\bm{t}))\ket{\phi_0}$ is a good approximation to $\ket{w_\star}$, i.e., we seek to minimize the global approximation error
\begin{equation}
    \mathcal{L}(\bm{t})
    =
    \frac{1}{2}
    \Vert
        \ket{w_\star}
        -
        \exp(T_{\leq p}(\bm{t}))\ket{\phi_0}
    \Vert^2.
    \label{eq:global-representation-error}
\end{equation}

The unweighted $L^2$ error provides a reference formulation of the approximation problem. For the numerical CCSD projections considered below, we use the rank-normalized objective introduced in
Eq.~\eqref{eq:rank-normalized-loss}.

\subsection{Cluster analysis}
\label{sec:cluster-analysis}

Cluster analysis concerns the inverse of the exponential parametrization. To that end, we introduce the coefficient matrix
\begin{equation}
    C(\bm{c})
    =
    \sum_{\mu\in\mathcal{I}}c_\mu X_\mu,
\end{equation}
so that the target vector in Eq.~\eqref{eq:target-expansion} can be written as
\begin{equation}
    \ket{w_\star}
    =
    \bigl(I+C(\bm{c})\bigr)\ket{\phi_0}.
\end{equation}
Since the excitation matrices generate a finite-dimensional nilpotent algebra, the series expansion of the logarithm terminates after finitely many terms. The cluster matrix corresponding to $\ket{w_\star}$ is therefore given explicitly by
\begin{equation}
    T(\bm{t})
    =
    \log\bigl(I+C(\bm{c})\bigr)
    =
    \sum_{k=1}^{N}
    \frac{(-1)^{k+1}}{k}C(\bm{c})^k.
    \label{eq:cluster-logarithm}
\end{equation}
Conversely,
\begin{equation}
    C(\bm{c})
    =
    \exp(T(\bm{t}))-I.
    \label{eq:cluster-exponential}
\end{equation}
Thus, when all excitation ranks are retained, cluster analysis is an exact algebraic change of coordinates between the linear coefficients $\bm{c}$ and the cluster amplitudes $\bm{t}$. This transformation can be evaluated recursively with respect to
the excitation rank. For $|\mu|=r$, define
\begin{equation}
    f_\mu(\bm{t})
    =
    \braket{
        \phi_\mu
        |
        \exp(T(\bm{t}))
        |
        \phi_0
    }.
\end{equation}
Since products of excitation matrices add their ranks, the coefficient map has the triangular form
\begin{equation}
    f_\mu(\bm{t})
    =
    t_\mu
    +
    P_\mu(\bm{t}_1,\ldots,\bm{t}_{r-1}),
    \qquad |\mu|=r,
    \label{eq:triangular-coefficient-map}
\end{equation}
where $P_\mu$ is a polynomial in amplitudes of lower rank~\cite{faulstich2025algebraic}. Hence, the amplitudes can be recovered successively from
\begin{equation}
    t_\mu
    =
    c_\mu
    -
    P_\mu(\bm{t}_1,\ldots,\bm{t}_{r-1}),
    \qquad |\mu|=r.
    \label{eq:cluster-analysis-recursion}
\end{equation}

When the cluster matrix is truncated at rank $p$, this recursion yields amplitudes $\bm{t}^{\mathrm{CA}}$ satisfying
\begin{equation}
    \braket{
        \phi_\mu
        |
        \exp(T_{\leq p}(\bm{t}^{\mathrm{CA}}))
        |
        \phi_0
    }
    =
    c_\mu,
    \qquad |\mu|\leq p.
    \label{eq:ca-exact-low-rank-matching}
\end{equation}
Truncated cluster analysis therefore reproduces exactly the coefficient blocks used in its construction. The higher-rank coefficients generated by the exponential, however, are fixed by the retained amplitudes and generally do not coincide with those of the target vector.

Consequently, cluster analysis solves an interpolation problem rather than a best-approximation problem. Let $\bm f_p(\bm t)$ denote the coefficient vector of $\exp(T_{\leq p}(\bm t))\ket{\phi_0}$, excluding the reference coefficient, and let $J_p(\bm t)$ be its Jacobian. For $\bm r(\bm t)=\bm c-\bm f_p(\bm t)$,
\begin{equation}
\nabla\mathcal L(\bm t)=-J_p(\bm t)^\top\bm r(\bm t).
\label{eq:least-squares-gradient}
\end{equation}
At the cluster-analysis amplitudes the low-order residual blocks vanish, but the remaining blocks can still contribute to this gradient. Cluster analysis is therefore not generally a stationary point of the fitting objective. This observation motivates allowing small low-order errors when they reduce the error in the other blocks. The balance depends on both the target coefficients and the weights used in the objective.

\subsection{Optimization by randomized sketching}
\label{sec:randomized-sketching}

With the coefficient map defined above, the full fitting problem is
\begin{equation}
\min_{\bm t}\mathcal L(\bm t),\qquad
\mathcal L(\bm t)=\frac12\|\bm c-\bm f_p(\bm t)\|_2^2
=\frac12\|\bm r(\bm t)\|_2^2.
\label{eq:full-optimization-problem}
\end{equation}
Its residual dimension grows combinatorially with the orbital and particle counts. A random linear map $S:\mathbb R^{|\mathcal I|}\to\mathbb R^m$, with $m\ll|\mathcal I|$, gives the sketched problem
\begin{equation}
\min_{\bm t}\mathcal L_S(\bm t),\qquad
\mathcal L_S(\bm t)=\frac12\|S\bm r(\bm t)\|_2^2.
\label{eq:sketched-optimization-problem}
\end{equation}
The purpose of the sketch is to preserve the norm of the residuals encountered during the optimization. Ideally,
\begin{equation}
    (1-\varepsilon)
    \left\|\bm{r}(\bm{t})\right\|^2
    \leq
    \left\|S\bm{r}(\bm{t})\right\|^2
    \leq
    (1+\varepsilon)
    \left\|\bm{r}(\bm{t})\right\|^2
    \label{eq:residual-embedding}
\end{equation}
holds for every parameter vector in a specified feasible region, with $0<\varepsilon<1$. If $\bm{t}_S$ and $\bm{t}_\star$ are minimizers of the sketched and full objectives on that same region, respectively, then Eq.~\eqref{eq:residual-embedding} implies
\begin{equation}
    \mathcal{L}(\bm{t}_S)
    \leq
    \frac{1+\varepsilon}{1-\varepsilon}
    \mathcal{L}(\bm{t}_\star).
\end{equation}
Indeed, $\mathcal L(\bm t_S)\leq\mathcal L_S(\bm t_S)/(1-\varepsilon)\leq\mathcal L_S(\bm t_\star)/(1-\varepsilon)\leq(1+\varepsilon)\mathcal L(\bm t_\star)/(1-\varepsilon)$. This is the usual residual-preservation argument underlying sketched least squares~\cite{woodruff2014sketching}, applied conditionally to the nonlinear residual set. We do not establish that the coefficient sampling used below satisfies this uniform bound. Moreover, numerical optimization may return only a local solution. A particularly simple sketch is obtained by sampling coefficient indices. Let $\mu_1,\ldots,\mu_m$ be sampled independently from $\mathcal{I}$ with probabilities $p_\mu>0$, and define
\begin{equation}
    \mathcal{L}_S(\bm{t})
    =
    \frac{1}{2m}
    \sum_{j=1}^{m}
    \frac{
        \left|r_{\mu_j}(\bm{t})\right|^2
    }{
        p_{\mu_j}
    }.
    \label{eq:sampled-loss-general}
\end{equation}
Then
\begin{equation}
    \mathbb{E}_S\!\left[
        \mathcal{L}_S(\bm{t})
    \right]
    =
    \mathcal{L}(\bm{t}).
\end{equation}
Hence, coefficient subsampling produces an unbiased estimator of the
global loss. More general sketching matrices, including random sign
maps and structured random projections, may be used in the same
framework.

For the many-body representation problem, the residual naturally
decomposes according to excitation rank:
\begin{equation}
\label{eq:excitation-block-cardinality}
    \mathcal{I}
    =
    \bigcup_{r=1}^{r_{\max}}\mathcal{I}_r,
    \qquad
    \mathcal{I}_r
    =
    \left\{
        \mu\in\mathcal{I}:|\mu|=r
    \right\}, 
    \quad {\rm with} \quad 
    |\mathcal{I}_r|
    =
    \binom{N}{r}
    \binom{K-N}{r},
\end{equation}
and
\begin{equation}
    \mathcal{L}(\bm{t})
    =
    \frac{1}{2}
    \sum_{r=1}^{r_{\max}}
    \sum_{\mu\in\mathcal{I}_r}
    \left|
        r_\mu(\bm{t})
    \right|^2.
    \label{eq:loss-by-excitation-rank}
\end{equation}
In particular, the rank-three and rank-four blocks may therefore contain combinatorially more coefficients than the rank-one and rank-two blocks.

In the remainder of this work, we consider the rank-two exponential parametrization, which is most commonly employed in practice,
\begin{equation}
    T_{\leq 2}(\bm{t})
    =
    T_1(\bm{t}_1)+T_2(\bm{t}_2).
\end{equation}
Cluster analysis exactly matches the rank-one and rank-two coefficient blocks. The rank-three and rank-four blocks are the first components that test how accurately the retained amplitudes reproduce the nonlinear structure of the target vector. Indeed, writing $P_r$ for the projection onto the rank-$r$ coefficient block, commutativity of the excitation matrices gives
\begin{align}
    P_3\exp(T_1+T_2)\ket{\phi_0}
    &=
    \left(
        T_1T_2+\frac{1}{6}T_1^3
    \right)\ket{\phi_0},
    \label{eq:rank-three-generated-block}\\
    P_4\exp(T_1+T_2)\ket{\phi_0}
    &=
    \left(
        \frac{1}{2}T_2^2
        +\frac{1}{2}T_1^2T_2
        +\frac{1}{24}T_1^4
    \right)\ket{\phi_0}.
    \label{eq:rank-four-generated-block}
\end{align}
These are the first coefficient blocks generated entirely by products of the retained amplitudes. Blocks beyond $r_{\max}$ are understood to be empty.

For a two-body electronic Hamiltonian, configurations with excitation ranks differing by more than two have zero coupling~\cite{helgaker2013molecular}. This provides additional motivation for examining triples and quadruples alongside singles and doubles. However, the exponential already contains higher-rank components, and the two-body structure does not close its evolution at rank four. The rank-four objective below is a computational surrogate, not an exact reduction of the full fitting problem.

We therefore first replace the full coefficient-space loss by
\begin{equation}
    \mathcal{L}_{\leq 4}(\bm{t})
    =
    \frac{1}{2}
    \sum_{r=1}^{4}
    \sum_{\mu\in\mathcal{I}_r}
    \left|
        r_\mu(\bm{t})
    \right|^2.
    \label{eq:rank-four-loss}
\end{equation}

The unweighted objective measures absolute coefficient errors, whose contributions depend on the magnitudes of the target rank blocks. To account for differences in scale across excitation ranks, we introduce a regularized rank-normalized least-squares objective.

For the CCSD parametrization, let
\begin{equation}
    r_\mu(\bm{t})
    =
    c_\mu
    -
    \left\langle \phi_\mu \middle|
    \exp\!\bigl(T_1(\bm{t}_1)+T_2(\bm{t}_2)\bigr)
    \middle| \phi_0 \right\rangle .
    \label{eq:ccsd-coefficient-residual}
\end{equation}
For each excitation rank, define
\begin{equation}
    B_q
    =
    \sum_{\mu\in\mathcal{I}_q}|c_\mu|^2,
    \qquad
    \alpha_q
    =
    \frac{w_q}{B_q+\lambda},
    \qquad q=1,\ldots,4,
    \label{eq:rank-normalization-weights}
\end{equation}
where $w_q>0$ and $\lambda>0$. The normalized objective is
\begin{equation}
    \mathcal{L}_{\mathrm{norm},\leq4}(\bm{t})
    =
    \frac{1}{2}
    \sum_{q=1}^{4}
    \alpha_q
    \sum_{\mu\in\mathcal{I}_q}|r_\mu(\bm{t})|^2.
    \label{eq:rank-normalized-loss}
\end{equation}

The sums run over distinct excitation configurations. The quantities $B_q$ are computed from the full target rank blocks and held fixed during each optimization. This requires access to those blocks, or another way of obtaining their norms, before the residual sampling can reduce repeated fitting work. We use $w_q=1$ unless otherwise stated. The denominator regularizer $\lambda$ prevents division by zero and limits the weight assigned to small rank blocks. When $B_q\gg\lambda$, the corresponding term approximates the relative squared error of that block. 

For a fixed target, this remains a nonlinear weighted least-squares problem. Defining
\begin{equation}
    \widetilde r_\mu(\bm{t})
    =
    \sqrt{\alpha_q}\,r_\mu(\bm{t}),
    \qquad \mu\in\mathcal{I}_q,\quad q=1,\ldots,4,
\end{equation}
gives $\mathcal{L}_{\mathrm{norm},\leq4}(\bm{t})
=\frac12\|\widetilde r(\bm{t})\|_2^2$.
The preceding sketching argument therefore applies to the weighted residual, provided that the sketch preserves the norms of the relevant weighted residuals. The resulting approximation guarantee concerns the weighted objective, rather than the original full $L^2$ error.

Given the combinatorial nature of the problem, the rank-one and rank-two blocks are evaluated exactly, while the rank-three and rank-four blocks are subsampled. Let
\begin{equation}
    S_q \subseteq \mathcal{I}_q,
    \qquad
    M_q = |\mathcal{I}_q|,
    \qquad
    m_q = |S_q|,
    \qquad q=3,4,
\end{equation}
where each $S_q$ is drawn uniformly without replacement within a nonempty rank block, with $1\leq m_q\leq M_q$. Contributions from empty blocks are omitted.

The unbiased scaled objective is
\begin{equation}
\begin{aligned}
    \widehat{\mathcal{L}}_{\mathrm{norm},S_3,S_4}(\bm{t})
    ={}&
    \frac{1}{2}
    \sum_{q=1}^{2}
    \alpha_q
    \sum_{\mu\in\mathcal{I}_q}|r_\mu(\bm{t})|^2 +
    \frac{1}{2}
    \sum_{q=3}^{4}
    \alpha_q\frac{M_q}{m_q}
    \sum_{\mu\in S_q}|r_\mu(\bm{t})|^2,
\end{aligned}
\label{eq:sampled-rank-normalized-loss}
\end{equation}
where the normalization weights $\alpha_q$ are defined in Eq.~\eqref{eq:rank-normalization-weights}. These weights are computed from the full target coefficient blocks and remain fixed during each optimization.

The factor $M_q/m_q$ compensates for the fraction of coefficients retained in each sampled block. Consequently, for each fixed $\bm t$,
\begin{equation}
    \mathbb{E}_{S_3,S_4}
    \left[
        \widehat{\mathcal{L}}_{\mathrm{norm},S_3,S_4}(\bm{t})
    \right]
    =
    \mathcal{L}_{\mathrm{norm},\leq4}(\bm{t}).
    \label{eq:normalized-loss-unbiasedness}
\end{equation}
Thus, the scaled objective is an unbiased estimator of the full rank-normalized objective through excitation rank four at each fixed parameter vector. This identity does not imply that its optimized value or fitted parameters are unbiased, since the fitted parameters depend on the sample.

The zero-sampling case is treated separately by omitting both higher-rank contributions. For unrestricted singles-and-doubles amplitudes, the resulting problem recovers the cluster-analysis-interpolation conditions.

The subsets $S_3$ and $S_4$ may either remain fixed throughout the optimization or be resampled periodically. A fixed sketch defines a deterministic sampled approximation to Eq.~\eqref{eq:rank-normalized-loss}. Periodic resampling exposes the optimization to different portions of the higher-rank coefficient blocks.

\subsection{Low-rank representation of the rank-two amplitudes}
\label{sec:low-rank}

For the rank-two parametrization, the dominant contribution is the fourth-order tensor
\begin{equation}
    \bm{t}_2=(t_{ij}^{ab}),
\end{equation}
which contains
\begin{equation}
    \binom{N}{2}
    \binom{K-N}{2}
    =
    \mathcal{O}
    \left(
        n_{\mathrm{occ}}^2n_{\mathrm{vir}}^2
    \right)
\end{equation}
independent entries, where $n_{\mathrm{occ}}$ denotes the number of electrons and $n_{\mathrm{vir}} = K - n_{\mathrm{occ}}$. In electronic-structure applications, these tensors often admit accurate low-rank representations~\cite{parrish2019rank}. Tensor compression can therefore be combined with sketching to reduce both the dimension of the objective and the dimension of the optimization space.

We first recall the hierarchical factorization underlying the low-rank parametrization. Consider a fourth-order tensor $V\in\mathbb{C}^{K\times K\times K\times K}$ satisfying the pairwise Hermitian symmetry
\begin{equation}
    V_{pqrs}=V_{rspq}^{*}.
    \label{eq:pairwise-tensor-symmetry}
\end{equation}
Forming and storing $V$ explicitly requires $\mathcal{O}(K^4)$ memory, while transformations of all four indices may require up to $\mathcal{O}(K^5)$ operations~\cite{vahtras1993integral}. A standard first reduction is a three-index factorization
\begin{equation}
    V_{pqrs}
    \approx
    \sum_{P=1}^{N_{\mathrm{aux}}}
    L_{pq}^{P}
    \left(L_{rs}^{P}\right)^{*},
    \label{eq:three-index-factorization}
\end{equation}
where $N_{\mathrm{aux}}$ is an auxiliary rank. Such a representation may be obtained, for example, through a Cholesky factorization~\cite{beebe1977simplifications} or fitting in an auxiliary basis~\cite{vahtras1993integral}.

A canonical polyadic decomposition of the three-index tensor~\cite{kolda2009tensor} yields
\begin{equation}
    L_{pq}^{P}
    \approx
    \sum_{\alpha=1}^{R}
    A_{p,\alpha}B_{q,\alpha}C_{P,\alpha},
    \label{eq:cpd-three-index}
\end{equation}
where $R$ is the canonical rank. Defining
\begin{equation}
\begin{aligned}
    D_{\alpha\beta}
    =
    \sum_{P=1}^{N_{\mathrm{aux}}}
    C_{P,\alpha}C_{P,\beta}^{*},\qquad\Lambda_{pq}^{\alpha}
    =
    A_{p,\alpha}B_{q,\alpha}.
\end{aligned}
\label{eq:core-and-pair-factors}
\end{equation}
and substituting into Eq.~\eqref{eq:three-index-factorization} yields
\begin{equation}
    V_{pqrs}
    \approx
    \sum_{\alpha,\beta=1}^{R}
    \Lambda_{pq}^{\alpha}
    D_{\alpha\beta}
    \left(\Lambda_{rs}^{\beta}\right)^{*}.
    \label{eq:factorized-four-index-tensor}
\end{equation}
The auxiliary index has thus been absorbed into the core matrix $D\in\mathbb{C}^{R\times R}$. In particular, $D$ is Hermitian under the definition in Eq.~\eqref{eq:core-and-pair-factors}, which preserves the pairwise symmetry in
\eqref{eq:pairwise-tensor-symmetry}.

Motivated by this construction, we represent the rank-two cluster amplitudes using factors
\begin{equation}
    A\in\mathbb{C}^{N\times R},
    \qquad
    B\in\mathbb{C}^{K\times R},
\end{equation}
and a core matrix $D\in\mathbb{C}^{R\times R}$. The corresponding unantisymmetrized tensor is
\begin{equation}
    \widetilde{t}_{ij}^{ab}(D;A,B)
    =
    \sum_{\alpha,\beta=1}^{R}
    A_{i,\alpha}B_{a,\alpha}
    D_{\alpha\beta}
    A_{j,\beta}B_{b,\beta}.
    \label{eq:factor-matrix-content}
\end{equation}
Equivalently, defining
\begin{equation}
    U_{ia,\alpha}
    =
    A_{i,\alpha}B_{a,\alpha},
\end{equation}
we have
\begin{equation}
    \widetilde{t}_{ij}^{ab}(D;A,B)
    =
    \sum_{\alpha,\beta=1}^{R}
    U_{ia,\alpha}D_{\alpha\beta}U_{jb,\beta}.
\end{equation}

In the spin-generalized formulation used in this paper, the rank-two amplitudes satisfy the antisymmetry relations
\begin{equation}
    t_{ij}^{ab}
    =
    -t_{ji}^{ab}
    =
    -t_{ij}^{ba}
    =
    t_{ji}^{ba}.
    \label{eq:t2-antisymmetry}
\end{equation}
These symmetries may be imposed explicitly by applying the antisymmetrizers in the reference and complementary indices, i.e.,
\begin{equation}
    t_{ij}^{ab}(D;A,B)
    =
    \mathcal{A}_{ij}^{ab}\widetilde{t}_{ij}^{ab}(D;A,B),
    \quad \text{where} \quad
    \mathcal{A}_{ij}^{ab}\widetilde{t}_{ij}^{ab}
    =
    \frac{1}{4}
    \bigl(
        \widetilde{t}_{ij}^{ab}
        - \widetilde{t}_{ji}^{ab}
        - \widetilde{t}_{ij}^{ba}
        + \widetilde{t}_{ji}^{ba}
    \bigr).
    \label{eq:antisymmetrized-factorization}
\end{equation}
When only coefficients with $i<j$ and $a<b$ are stored, the remaining entries are recovered from Eq.~\eqref{eq:t2-antisymmetry}. This representation replaces the dense tensor by the factors
$A$, $B$, and $D$. Its storage requirement is
\begin{equation}
    \mathcal{O}
    \left(
        (N+K)R+R^2
    \right),
    \label{eq:factorized-storage}
\end{equation}
rather than
$\mathcal{O}(N^2 K^2)$. If $A$ and $B$ are fixed, the pair factors $U_{ia,\alpha}$ can be precomputed at a one-time cost of $\mathcal{O}(N K R)$, with a memory requirement of
\begin{equation}
    \mathcal{O}
    \left(
        NKR+R^2
    \right).
\end{equation}
For large systems, the factor matrices $A$ and $B$ can be fixed before the iteration begins~\cites{kinoshita2003singular,parrish2019rank,hohenstein2022rank}. The optimization variables are then reduced to the $\mathcal{O}(R^2)$ entries of the core matrix $D$. Alternatively, $A$ and $B$ can be optimized together with $D$. The rank-constrained cluster matrix is
\begin{equation}
    T_{2,R}(D;A,B)
    =
    \sum_{i<j}\sum_{a<b}
    t_{ij}^{ab}(D;A,B)X_{ij}^{ab},
    \label{eq:low-rank-cluster-matrix}
\end{equation}
and the corresponding coefficient map is
\begin{equation}
    f_\mu(D;A,B)
    =
    \braket{
        \phi_\mu
        |
        \exp\!\left(
            T_1+T_{2,R}(D;A,B)
        \right)
        |
        \phi_0
    }.
    \label{eq:low-rank-coefficient-map}
\end{equation}

For fixed factor matrices $A$ and $B$ and fixed single-excitation amplitudes, the core matrix is determined by minimizing the
scaled objective:
\begin{equation}
    D^\star
    \in
    \operatorname*{arg\,min}_{D\in\mathbb{R}^{R\times R}}
    \widehat{\mathcal{L}}_{\mathrm{norm},S_3,S_4}(D;A,B),
    \label{eq:lowrank-normalized-minimization}
\end{equation}
where
\begin{equation}
\begin{aligned}
    &\widehat{\mathcal{L}}_{\mathrm{norm},S_3,S_4}(D;A,B) =
    \frac{1}{2}
    \sum_{q=1}^{2}
    \alpha_q
    \sum_{\mu\in\mathcal{I}_q}
    |c_\mu-f_\mu(D;A,B)|^2 +\frac{1}{2}
    \sum_{q=3}^{4}
    \alpha_q\frac{M_q}{m_q}
    \sum_{\mu\in S_q}
    |c_\mu-f_\mu(D;A,B)|^2.
\end{aligned}
\label{eq:lowrank-normalized-loss}
\end{equation}
Here, $\alpha_q$ is defined in Eq.~\eqref{eq:rank-normalization-weights}, and $M_q=|\mathcal{I}_q|$ and $m_q=|S_q|>0$.

All quantities other than $D$ are held fixed for each fixed-sketch optimization. Since the single-excitation amplitudes are fixed, the rank-one contribution is constant with respect to $D$ and may be omitted without changing the minimizer. When $\bm{t}_1$, $A$, and $B$ are optimized as well, the same objective is minimized over $(\bm{t}_1,A,B,D)$, with $f_\mu$ regarded as a function of all four.

Sketching and tensor compression therefore act on complementary parts
of the problem. Sketching reduces the number of coefficient residuals
used to evaluate the objective, whereas the low-rank representation
reduces the number of amplitudes over which the objective is
optimized. Moreover, the sampled residuals and their derivatives can
be evaluated directly from $A$, $B$, and $D$ without forming the dense
rank-two tensor. Their combination reduces both the per-iteration cost
and the dimension of the optimization problem.
Instead of constructing the factors from an intermediate tensor
decomposition, they may be determined directly by minimizing the
coefficient residuals. In this case, the low-rank coefficient map is
regarded as a function of all three factors.

\subsection{Direct optimization of the low-rank factor}
The preceding construction determines the low-rank factors through the decomposition of an intermediate three-index tensor. An alternative is to determine $A$, $B$, and $D$ directly from the target rank-two amplitude tensor loss function.

For a prescribed rank $R$, the unantisymmetrized tensor generated by
the factors is
\begin{equation}
\widetilde{t}_{ij}^{ab}(A,B,D)
=
\sum_{\alpha,\beta=1}^{R}
A_{i,\alpha}B_{a,\alpha}
D_{\alpha\beta}
A_{j,\beta}B_{b,\beta}.
\label{eq:t2-reconstruction}
\end{equation}
The required fermionic antisymmetry is imposed by
\begin{equation}
t_{ij}^{ab}(A,B,D)
=
\mathcal{A}_{ij}^{ab}
\widetilde{t}_{ij}^{ab}(A,B,D).
\label{eq:antisymmetrized-t2}
\end{equation}

Let $\bm{t}_2=(t_{ij}^{ab})$ denote the target rank-two amplitude
tensor and let
\begin{equation}
\bm{t}_{2,R}(A,B,D)
=
\left(
t_{ij}^{ab}(A,B,D)
\right)
\end{equation}
denote its rank-$R$ approximation. The factors can then be determined
by minimizing the tensor reconstruction loss
\begin{equation}
\begin{aligned}
\mathcal{J}_{t_2}(A,B,D)
=
\frac{1}{2}
\lVert
\bm{t}_2-\bm{t}_{2,R}(A,B,D)
\rVert_{\mathrm{F}}^{2}
\
=
\frac{1}{2}
\sum_{i,j}
\sum_{a,b}
\left|
t_{ij}^{ab}
-
t_{ij}^{ab}(A,B,D)
\right|^{2}.
\label{eq:low-rank-optimization-loss}
\end{aligned}
\end{equation}
Accordingly, the optimized factors are defined by
\begin{equation}
(A_{\star},B_{\star},D_{\star})
\in
\operatorname*{arg\,min}_{A,B,D}
\mathcal{J}_{t_2}(A,B,D).
\label{eq:optimization-low-rank}
\end{equation}

Because both the target and reconstructed tensors satisfy the antisymmetry relations, the loss may equivalently be evaluated using only the independent amplitudes:
\begin{equation}
\mathcal{J}_{t_2}(A,B,D)
=
2
\sum_{i<j}
\sum_{a<b}
\left|
t_{ij}^{ab}
-
t_{ij}^{ab}(A,B,D)
\right|^{2}.
\label{eq:low-rank-loss-upper-triangular}
\end{equation}
The factor of two in Eq.~\eqref{eq:low-rank-loss-upper-triangular} follows from the four symmetry-related entries associated with each independent amplitude and the factor of $1/2$ in Eq.~\eqref{eq:low-rank-optimization-loss}. Since this constant does not affect the minimizer, it may be omitted in practical implementations.

Unlike the factorization-based construction, this optimization does not require an auxiliary three-index representation. Instead, it selects the factors that best reproduce the target rank-two amplitudes within the prescribed low-rank parametrization.

Although the joint optimization of $A$, $B$, and $D$ may become computationally expensive for large systems, it needs to be performed only once when a sufficiently accurate initial approximation to the target amplitudes $t_{ij}^{ab}$ is available. The resulting factor matrices $A$ and $B$ can subsequently be held fixed, so that later refinements require updating only the core matrix $D$. This strategy amortizes the cost of the initial factor optimization while reducing each subsequent optimization problem to only $\mathcal{O}(R^2)$ variational parameters.

\subsection{Fitting procedure}
\label{sec:fitting-procedure}

For a prescribed target, the fitting procedure consists of the following steps.
\begin{enumerate}
\item Choose the retained amplitudes and an initial parameter vector. For a compressed representation, construct the factors described in Section~\ref{sec:low-rank} and specify which variables are held fixed.
\item Compute the target block norms $B_q$ and set the weights $\alpha_q$. Retain all singles and doubles residuals and draw the requested numbers of triples and quadruples indices uniformly without replacement.
\item Apply the numerical optimizer to Eq.~\eqref{eq:sampled-rank-normalized-loss}, or its compressed counterpart. In a fixed-sketch calculation, retain the sample throughout the fit. In a resampled calculation, refresh the higher-order samples at the prescribed interval.
\item Assess the fitted representation in the chosen coefficient metric and, for the evolution examples, evaluate the energy error.
\end{enumerate}

\section{Results}
\label{sec:results}
\par In this section, we present a series of numerical experiments to scrutinize the proposed algorithm. We first evaluate the accuracy and convergence properties of our optimization-based projection onto the coupled-cluster manifold, particularly highlighting the efficacy of the stochastic subsampling strategy. Subsequently, we demonstrate the practical utility of our hierarchical low-rank approximation methods through concrete applications in quantum chemistry, including the compression of coupled cluster amplitudes and the stabilization of imaginary-time evolution.
For intermediately normalized states, we define the per-rank RMS relative CI error as
\begin{equation}
e_{\mathrm{RMS}}
=
\left(
\frac{1}{r_{\max}+1}
\sum_{q=1}^{r_{\max}}
\frac{\|P_q(w-w_\star)\|_2^2}
     {\|P_qw_\star\|_2^2}
\right)^{1/2}.
\end{equation}

All simulations are performed using \texttt{Julia 1.11.9} as well as \texttt{PySCF 2.10.0}~\cites{sun2015libcint,sun2018pyscf,sun2020recent}. All optimization problems are solved utilizing the \texttt{Optimization.jl} and \texttt{Optim.jl} packages~\cites{mogensen2018optim,dixit2023optimization}.

\subsection{Stability of the exponential parametrization}\label{sec:stability}

\begin{figure}[ht!]
    \centering
    \includegraphics[width=\linewidth]{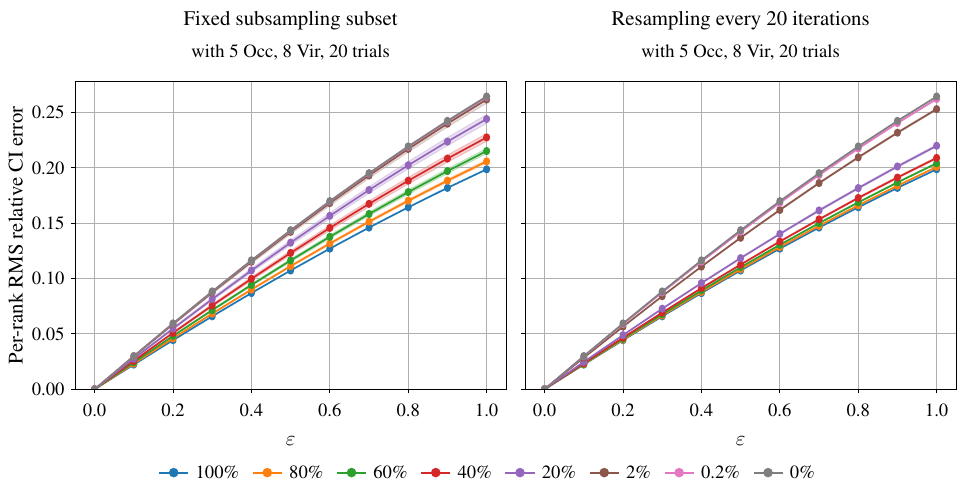}
    \caption{Comparison of per-rank RMS relative errors for subsampling-based fitting on the CC manifold, using 5 occupied and 8 virtual orbitals. No sampling compensation is applied. Curves and shading show the mean and one sample standard deviation over 20 trials. Left: a fixed subset of third- and fourth-order terms in the loss function is subsampled and used throughout the BFGS iterations. Right: the subsampled subset is periodically resampled every 20 BFGS iterations.}
    \label{fig:eps_T_CCSD_subsample}
\end{figure}

In this section, we investigate the numerical stability of the sketched optimization protocol to the loss function Eq.~\eqref{eq:sampled-rank-normalized-loss} without compensation. To that end, we consider the target state
\begin{equation}
\label{eq:StabilityTargetState}
\ket{\Psi_\varepsilon}=\exp(\hat{T}_1({\bf t_1})+\hat{T}_2({\bf t_2})+\varepsilon \, \hat{T}_3({\bf t_3}))\ket{\phi_0},
\end{equation}
where the entries of ${\bf t_1}, {\bf t_2}, {\bf t_3}$ are independently drawn from a normal distribution while ensuring the tensors obey the symmetry in Eq.~\eqref{eq:t2-antisymmetry}, and $\varepsilon\in [0,1]$ controls the scale of third-order excitation, i.e., as the parameter $\varepsilon$ increases, the target state is removed from the CCSD manifold.  

This study uses BFGS from zero initial amplitudes and the objective without the compensation factor $M_q/m_q$. A fixed-sketch fit runs BFGS to convergence. A resampled fit draws a new sample after every 20 BFGS iterations. Each restart uses an initial step length of $0.1$ with a backtracking line search, and the step length is multiplied by $0.996$ after every ten samples. The fit stops when the full objective changes by less than $10^{-8}$ between consecutive samples, or after 2000 samples. Zero sampling is treated as the separate cluster-analysis baseline.

We first consider a fixed sketch, in which the sampled third- and fourth-order coefficient residuals are selected once and retained throughout the BFGS iterations; see the left panel of Fig.~\ref{fig:eps_T_CCSD_subsample}. For $\varepsilon=0$, the target belongs to the CCSD manifold and all sampling ratios recover the target to numerical accuracy. As $\varepsilon$ increases, the target is progressively displaced from the CCSD manifold and the approximation error increases accordingly. Across the entire range of $\varepsilon$, the full fit ($100\%$) yields the smallest error, while cluster analysis ($0\%$) yields the largest. The intermediate sampling ratios are ordered between these two limiting cases.

This behavior illustrates the distinction between cluster analysis and the global approximation perspective developed in Sec.~\ref{sec:randomized-sketching}. Cluster analysis uses only the coefficient blocks represented explicitly in the truncated cluster operator, whereas the sketched optimization incorporates additional information from the higher-order coefficient blocks. Even when only a fraction of these coefficients is included, the resulting approximation is systematically improved relative to cluster analysis. Increasing the sampling ratio progressively brings the solution toward the full optimization, suggesting a continuous trade-off between the cost of evaluating the sketched objective and the fidelity of the resulting representation. 

The right panel of Fig.~\ref{fig:eps_T_CCSD_subsample} shows the corresponding behavior when the sampled coefficient sets are refreshed every 20 BFGS iterations. We again observe a stable ordering between cluster analysis and the full optimization over the complete range of $\varepsilon$. Periodic resampling exposes the optimization to different portions of the higher-order coefficient space during the iteration and therefore provides an alternative to optimizing against a single fixed realization of the sketch.

\subsection{Effect of the low-rank approximation}\label{sec:lowrank}

\begin{figure}[ht!]
    \centering
    \includegraphics[width=\linewidth]{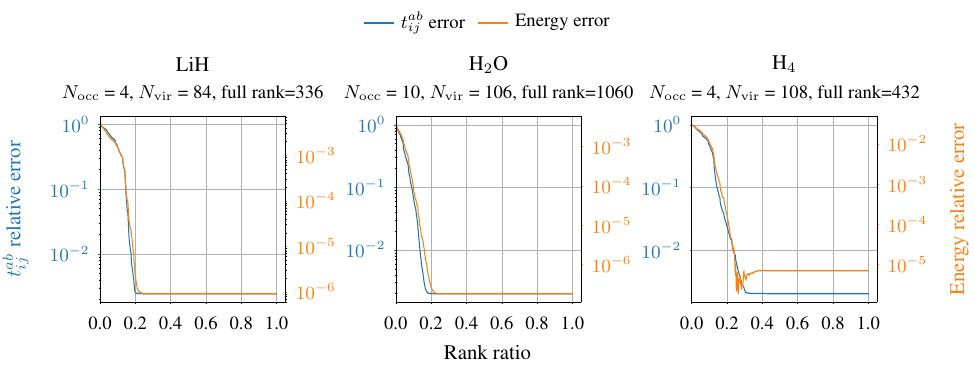}
    \caption{Effect of SVD rank truncation on the core of the MP2 amplitudes. The relative error of the amplitudes $t_{ij}^{ab}$ and the MP2 energy are plotted as functions of the retained SVD rank ratio of the core matrix $D$. Results are shown for LiH, H$_2$O, and H$_4$ in the cc-pVTZ basis~\cite{dunning1989gaussian}. $\mathrm{LiH},\mathrm{H_2O}$ are in equilibrium geometry, and $\mathrm{H_4}$ is in square geometry~\cite{piecuch1994application} with side length 2 Bohr.}
    \label{fig:low_rank_D}
\end{figure}

The previous subsection validates the stability of the optimization-based projection when the CCSD amplitudes are represented explicitly. We now study the complementary question, whether the low-rank parametrization introduced in Sec.~\ref{sec:low-rank} can reduce the numerical cost of the fitting doubles amplitudes without significantly degrading the representation accuracy. To that end, we perform two sets of experiments: First, we investigate the static compressibility of the doubles amplitudes generated from molecular data, similar to~\cites{pierce2025using,pierce2021robust,kinoshita2003singular,parrish2019rank,bell2010higher}. Second, we impose the rank-constrained parametrization directly inside the projection step and compare it with the cluster analysis and the unconstrained optimization-based fit.

We begin by evaluating the low-rank approximation accuracy of the $t_{ij}^{ab}$ amplitude tensor. Throughout this investigation, we discretize the system at the cc-pVTZ~\cite{dunning1989gaussian} and cc-pVTZ-RI~\cite{weigend2002efficient} level of theory to generate the physically realistic amplitude tensors. 
Next, we employ second-order Møller-Plesset perturbation theory (MP2) to obtain the factor matrices $A^{\rm (MP2)}$, and $B^{\rm (MP2)}$ in Eq.~\eqref{eq:factor-matrix-content}. More precisely, we use the Laplace transformation to compress the MP2 denominator, and the numerator is compressed using density fitting, i.e.,

\begin{equation}
t_{ijab}^{\rm (MP2)}
=
\frac{\langle ab||ij\rangle}
{\varepsilon_i+\varepsilon_j-\varepsilon_a-\varepsilon_b}
\approx
-\sum_{\ell=1}^{R_\Delta}
\sum_{P=1}^{N_{\mathrm{aux}}}
\omega_\ell
e^{-\alpha_\ell(\varepsilon_a-\varepsilon_i)}
e^{-\alpha_\ell(\varepsilon_b-\varepsilon_j)}
\left(
L_{ai}^{P}L_{bj}^{P}
-
L_{aj}^{P}L_{bi}^{P}
\right),
\end{equation}
where $R_\Delta$ denotes the number of quadrature points, and then apply a CPD based alternating least squares procedure yielding the factor matrices $A^{\rm (MP2)}$ and $B^{\rm (MP2)}$, i.e.,
\begin{equation}
\sqrt{\omega_\ell}e^{-\alpha_\ell(\varepsilon_a-\varepsilon_i)}
L_{ai}^{P}
\approx 
    \sum_{r=1}^R A^{\rm (MP2)}_{i,r} B^{\rm (MP2)}_{a,r} C_{(P,\ell),r}.
\end{equation}

Given the factor matrices, we construct the core matrix
$D=C^\top C$ and obtain
\begin{equation}
\begin{aligned}
t_{ijab}^{\rm (MP2)}
&\approx -\sum_{r,s=1}^{R}
\left(
A^{\rm (MP2)}_{i,r} B^{\rm (MP2)}_{a,r} D_{rs}
A^{\rm (MP2)}_{j,s} B^{\rm (MP2)}_{b,s}
-
A^{\rm (MP2)}_{j,r} B^{\rm (MP2)}_{a,r} D_{rs}
A^{\rm (MP2)}_{i,s} B^{\rm (MP2)}_{b,s}
\right) \\
&= -\sum_{r,s=1}^{R}
\left(
A^{\rm (MP2)}_{i,r} A^{\rm (MP2)}_{j,s}
-
A^{\rm (MP2)}_{j,r} A^{\rm (MP2)}_{i,s}
\right)
D_{rs} B^{\rm (MP2)}_{a,r} B^{\rm (MP2)}_{b,s} \\
&= -\sum_{r,s=1}^{R}
A^{\rm (MP2)}_{i,r} A^{\rm (MP2)}_{j,s} D_{rs}
\left(
B^{\rm (MP2)}_{a,r} B^{\rm (MP2)}_{b,s}
-
B^{\rm (MP2)}_{b,r} B^{\rm (MP2)}_{a,s}
\right).
\end{aligned}
\end{equation}

This idea forms the backbone of what is known as rank-reduced CC~\cites{parrish2019rank,hohenstein2022rank}.
Reducing the rank of the core matrix $D$ is now indicative of the numerical robustness of the cluster amplitudes to low-rank approximations in the rank-reduced form. Figure~\ref{fig:low_rank_D} shows how error accumulates in $t_{ij}^{ab}$ and MP2 energy when reducing the rank of D by SVD.

\begin{figure}[ht!]
    \centering
    \includegraphics[width=0.6\linewidth]{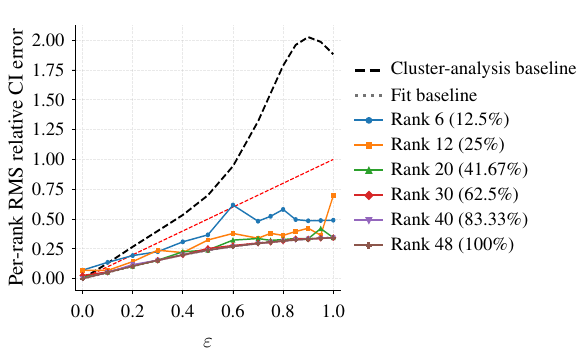}
    \caption{Effect of the rank-constrained parametrization on the projection accuracy as the target state moves away from the CCSD manifold. The target state is generated from Eq.~\eqref{eq:StabilityTargetState2} with denominator regularizer $\lambda=10^{-4}$ for H$_4$ excited state (6-31G basis). Rank percentages are relative to the full rank $R=48$. ``Cluster-analysis baseline'' denotes the amplitudes obtained from the cluster-analysis relation, ``Fit baseline'' denotes the unconstrained solution of Eq.~\eqref{eq:rank-normalized-loss}. The red dashed line $y=\varepsilon$ indicates the reference for linear error growth.}
    \label{fig:h4_low_rank}
\end{figure}

We next investigate whether the low-rank parametrization preserves the accuracy of the projection onto the CCSD manifold. We consider the target state of the form
\begin{equation}
\label{eq:StabilityTargetState2}
\ket{\Psi_\varepsilon}=\exp\left[\hat{T}_1({\bf t_1})+\hat{T}_2({\bf t_2})+\varepsilon \, (\hat{T}_3({\bf t_3})+\hat{T}_4({\bf t_4}))\right]\ket{\phi_0},
\end{equation}
where $\bf{t_1},\cdots,\bf{t_4}$ are evaluated from the fourth-order cluster analysis of the fourth-excited state of $\mathrm{H_4}$ in the 6-31G basis~\cite{ditchfield1971self}, which is in an isosceles trapezoid with side length 2 Bohr and an opening angle of $3^\circ$~\cite{paldus1993application}. For each value of $\varepsilon$, we compare three types of approximations: (1) the second-order cluster analysis result, (2) the unconstrained optimization-based fit of Eq.~\eqref{eq:rank-normalized-loss}, and (3) the optimization with the doubles amplitudes represented by a factorization of rank $R$. 

Figure~\ref{fig:h4_low_rank} shows that the approximation errors increase overall with $\varepsilon$, as expected, because the contribution of the triple-and-quadruple-excitation operator moves the target state progressively farther from the CCSD manifold. The rank dependence exhibits a clear saturation behavior. The low-rank results with $R=6$ and $R=12$ show larger point-to-point fluctuations and occasional optimization outliers, whereas the curves for higher $R$s are nearly indistinguishable and closely follow the unconstrained fit. Thus, this experiment suggests that a moderate rank is sufficient to retain most of the accuracy of the full optimization.

\subsection{Projected imaginary-time evolution} \label{sec:imaginary-time-evolution}

\begin{figure}[ht!]
    \centering
    \includegraphics[width=\linewidth]{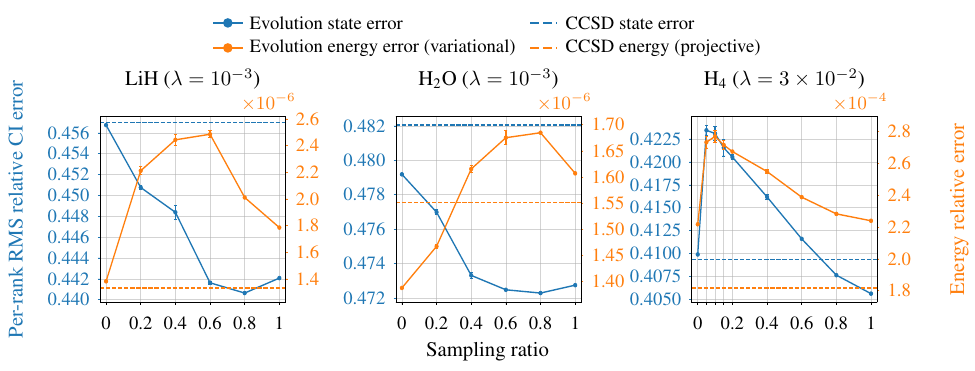}
    \caption{
    Accuracy of projected imaginary-time evolution as a function of the sampling ratio of the third- and fourth-order residual blocks for LiH, H$_2$O, and H$_4$. All runs use full-rank CCSD amplitudes and HF initialization, with rank-normalized fitting, and $\lambda$ denotes the denominator regularizer. For sampling ratios strictly between zero and one, markers and error bars give the mean and sample standard deviation over three sampling seeds. Horizontal dashed lines show conventional CCSD errors, using projective energies and the same per-rank state metric, evaluated against the same FCI references. A sampling ratio of zero corresponds to cluster analysis.
    }
    \label{fig:im_evo_sampled}
\end{figure}

The preceding experiments considered the approximation problem at a single target vector. We now investigate how the proposed optimization-based projection behaves when it is embedded in an iterative procedure. To this end, we consider imaginary-time evolution. Related approaches propagate CC amplitudes~\cite{ai2026imaginary} or project evolving states onto nonlinear wave-function classes~\cites{schwarz2017projector,kochkov2018variational}. At each time step, the ambient evolution generates a new target vector, which is subsequently approximated within the CCSD parametrization. The details of the evolution-and-projection scheme are summarized in Appendix~\ref{app:ImagTimEval}. In this setting, errors introduced by the projection are propagated through subsequent time steps, providing a more stringent test than the static approximation experiments of Secs.~\ref{sec:stability} and~\ref{sec:lowrank}.

All imaginary-time experiments use LiH and H$_2$O in the STO-3G basis~\cite{hehre1969self} and H$_4$ in the 6-31G basis~\cite{ditchfield1971self}. LiH has a bond length of $1.595$~\AA; H$_2$O has an O--H bond length of $0.957$~\AA\ and a bond angle of $104.5^\circ$; H$_4$ is an isosceles trapezoid with side length 2 Bohr and opening angle $\pi/14\approx 12.9^\circ$.

We first isolate the effect of randomized sketching by retaining a full representation of the CCSD amplitudes and varying only the fraction of the third- and fourth-order coefficient blocks entering the projection objective. A sampling ratio of zero corresponds to the cluster-analysis projection, whereas a ratio of one corresponds to the full optimization problem. Figure~\ref{fig:im_evo_sampled} reports the resulting state and energy errors after the imaginary-time evolution for LiH, H$_2$O, and H$_4$.

Figure~\ref{fig:im_evo_sampled} shows that incorporating information from higher-order coefficient blocks can improve the state approximation beyond the cluster-analysis baseline, although the improvement is modest and system-dependent. For LiH and H$_2$O, every nonzero sampling ratio reduces the state error, and a sampling ratio of $0.6$ already matches the improvement obtained with the complete blocks. For H$_4$, in contrast, sampling ratios up to $0.6$ increase the state error relative to cluster analysis, and only ratios of $0.8$ and above improve on it. With the complete blocks, the state errors of all three molecules are slightly lower than those of conventional CCSD.

The energy error responds differently. For all three molecules and every nonzero sampling ratio, the variational energy error of the fitted evolution exceeds that of the cluster-analysis evolution and varies non-monotonically with the sampling ratio, although the differences are small in absolute terms, at most $0.12$~mHa. This distinction is natural because the optimization step minimizes a representation error in the state space rather than an energy functional. The numerical results therefore emphasize that the primary benefit of the proposed projection is an improvement in the representation of the wavefunction itself.

\begin{figure}[ht!]
    \centering
    \includegraphics[width=\linewidth]{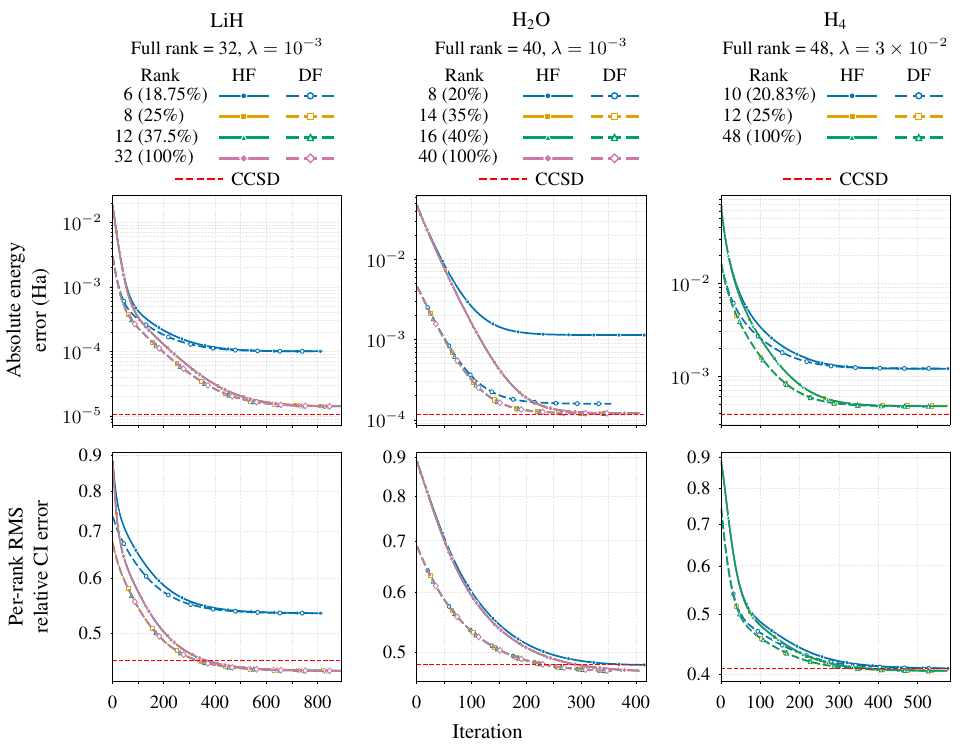}
    \caption{
    Convergence of imaginary-time evolution over the CCSD manifold with low-rank doubles for LiH, H$_2$O, and H$_4$. The upper panels show absolute variational energy errors with respect to FCI, in Hartree, while the lower panels show per-rank RMS relative CI errors with respect to the corresponding FCI state. Here, $\lambda$ denotes the denominator regularizer used in the normalized loss function. Solid curves (HF) are initialized by a one-step evolution from the reference state, whereas dashed curves (DF) use density-fitting/Laplace initialization. Different retained tensor ranks are compared, including the full-rank parametrization. Red dashed horizontal lines show conventional CCSD reference errors, using projective energies in the upper panels and the same per-rank state metric in the lower panels, evaluated against the same FCI references.
    }
    \label{fig:im_one_evo}
\end{figure}

We next isolate the effect of the low-rank parametrization introduced in Sec.~\ref{sec:low-rank}. In contrast to the previous experiment, no subsampling is applied here. Instead, we study how restricting the double-excitation amplitudes to a low-rank representation affects the convergence of the projected imaginary-time evolution. Figure~\ref{fig:im_one_evo} shows the resulting energy and state error for several retained ranks. We additionally compare two initializations: a one-step evolution from the reference state, denoted by HF, and an initialization obtained from the density-fitting/Laplace construction, denoted by DF.

The results in Fig.~\ref{fig:im_one_evo} show that the projected evolution remains stable under substantial compression of the double-excitation amplitudes. Increasing the retained rank generally lowers the asymptotic error and brings the low-rank evolution closer to the full-rank result. At the same time, considerably smaller ranks already reproduce much of the accuracy of the full parametrization, indicating that the double-excitation component contains significant low-rank structure.

The choice of initialization affects the convergence trajectory, but the attainable accuracy is governed primarily by the retained rank. The density-fitting/Laplace initialization can provide a more favorable starting representation, while the subsequent evolution is ultimately limited by the expressive capacity of the chosen low-rank parametrization.

\begin{figure}[ht!]
    \centering
    \includegraphics[width=\linewidth]{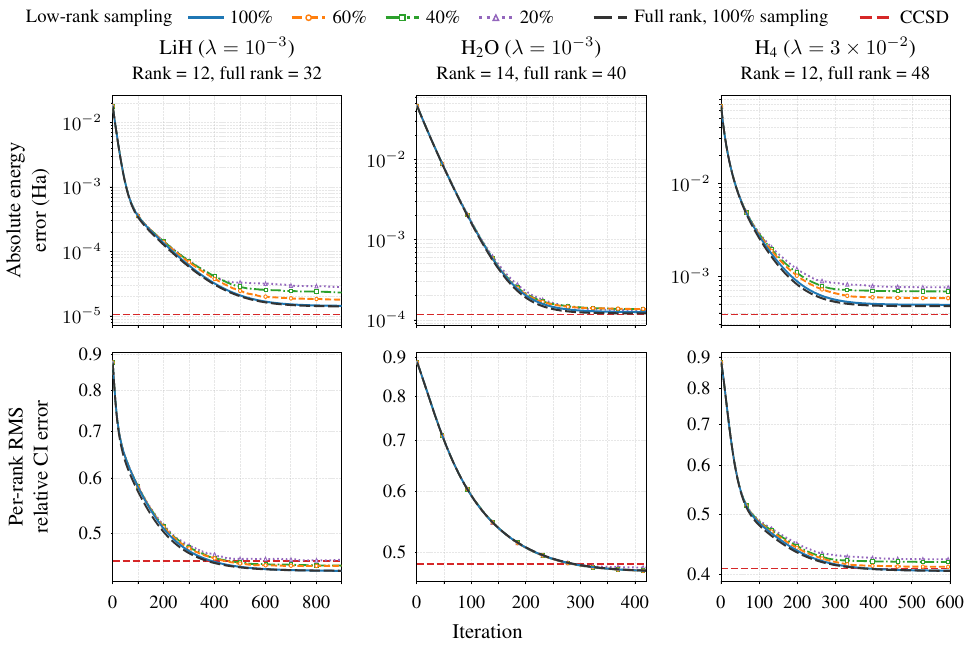}
    \caption{
    Projected imaginary-time evolution with combined low-rank parametrization and residual subsampling for LiH, H$_2$O, and H$_4$. All runs use HF initialization and rank-normalized fitting with sampling compensation; $\lambda$ denotes the denominator regularizer. Upper panels show absolute variational energy errors with respect to FCI, in Hartree, and lower panels show per-rank RMS relative CI errors. Colored curves use ranks $12$, $14$, and $12$ for LiH, H$_2$O, and H$_4$, respectively, with $100\%$, $60\%$, $40\%$, or $20\%$ sampling of triples and quadruples residuals; singles and doubles are retained in full. Black dash curves use full rank and $100\%$ sampling. Red dashed lines show conventional CCSD reference errors, using projective energies and the same per-rank state metric, evaluated against the same FCI references.
    }
    \label{fig:im_one_evo_combined}
\end{figure}

Taken together, the two experiments in this subsection examine two distinct sources of computational reduction. The first studies subsampling of the projection objective while retaining a full parametrization of the amplitudes; the second studies compression of the amplitude representation without subsampling the objective. Finally, we combine residual subsampling and amplitude compression in Fig.~\ref{fig:im_one_evo_combined}, using HF initialization. The state-error curves remain close across the tested sampling ratios, while smaller samples give larger late-time energy errors, particularly for LiH and H$_4$.

\section{Conclusion}
We have investigated the approximation of antisymmetric functions by the truncated coupled-cluster exponential ansatz. For a prescribed target, {\it cluster analysis} selects parameters via interpolating low-order coefficient blocks. We instead use weighted nonlinear least-squares fitting to incorporate higher-order target coefficients in order to reduce the global error. Randomized residual sampling and a low-rank parametrization of the rank-two amplitude tensor may further reduce the number of fitting equations and adjustable parameters for large systems, respectively.

This approximation problem complements analyses of the projected coupled-cluster equations, which establish quasi-optimality estimates under suitable assumptions~\cite{schneider2009analysis,rohwedder2013error}. The present work addresses the related computational problem of approximating a prescribed target in a selected, weighted coefficient metric. The polynomial images studied in~\cite{faulstich2024coupled,faulstich2025algebraic} provide the geometric setting: cluster analysis and least-squares fitting select different points within the same truncated exponential image. The choice of coefficient blocks and weights determines the approximation criterion.

Residual sampling connects this problem to randomized least squares~\cite{woodruff2014sketching}, while parameter compression draws on low-rank representations developed in coupled-cluster and tensor-factorization methods~\cite{kinoshita2003singular,parrish2019rank,hohenstein2022rank,pierce2021robust,pierce2025using,pierce2025toward,pierce2026cpd}. The numerical experiments demonstrate reductions in the weighted coefficient error relative to interpolation and quantify its dependence on the sampling ratio and tensor rank. Periodic resampling improves the accuracy obtained from small samples in the synthetic tests, and the molecular examples show that reduced tensor ranks can achieve accuracies close to the unrestricted fit. Repeated fitting during imaginary-time evolution illustrates the use of both reductions for a sequence of changing targets.

A further application arises when a state obtained by another computational method is converted into coupled-cluster form. In hybrid quantum--classical calculations, cluster analysis is used to construct tailored coupled-cluster methods~\cite{scheurer2024tailored,erhart2024coupled,erhart2025coupled,lin2026tailored} or classical surrogates of quantum states~\cite{lenihan2025excitation}. These applications motivate incorporating available higher-order coefficients when selecting the retained parameters. Whether the resulting improvement in coefficient approximation also improves tailored energies or surrogate observables remains to be investigated.

The current implementation constructs full coefficient vectors and operators, which limits the sizes of the problems considered. Extending the method to larger systems requires direct evaluation of sampled residuals from the compressed representation. Further mathematical questions concern the gap between interpolation and best approximation, bounds relating sample size and tensor rank to approximation error, and the propagation of errors under repeated fitting. These questions would provide a basis for adaptive choices of residual samples~\cite{adcock2023cs4ml} and tensor ranks.

\section*{Code and data availability}
The source code, data, and scripts for reproducing all
numerical results reported in this paper are available at
\url{https://github.com/dishangti/ClusterAnsatz.jl}.

\newpage
\bibliographystyle{amsmath}
\bibliography{references} 

\newpage

\appendix

\section{Second quantization formalism}
Let $X = \mathbb{R}^3 \times \{\pm 1/2\}$ denote the spatial-spin coordinate space for a single electron. The single-particle states are approximated within a finite-dimensional subspace $\mathcal{H} \subset \mathcal{H}^1(X)$ spanned by a set of basis functions (orbitals) \cite{faulstich2024recent}. For an $N$-electron system, the physical state is described by a normalized, fully antisymmetric wavefunction $\Psi \in \bigwedge^N \mathcal{H}$, whose behavior is governed by the stationary Schrödinger equation:\begin{equation}\hat{H}|\Psi \rangle = E|\Psi \rangle.\end{equation}Our primary interest lies in the zero-temperature regime, specifically in finding the ground state and its corresponding lowest energy $E_0$. Under the Born–Oppenheimer approximation, the non-relativistic effective Hamiltonian for $N_e$ electrons and $N_\alpha$ clamped nuclei (with charges $Z_j$ at fixed positions $\bm{R}_j$) is explicitly given by \cite{pfau2020ab}:
\begin{equation}\label{equ-Hamiltonian}
\hat{H} = 
- \frac{1}{2} \sum_{i=1}^{N_e} \nabla_i^2 
- \sum_{i=1}^{N_e} \sum_{j=1}^{N_\alpha} \frac{Z_j}{|\bm{r}_i - \bm{R}_j|} 
+ \sum_{i=1}^{N_e} \sum_{j<i}^{N_e} \frac{1}{|\bm{r}_i - \bm{r}_j|},
\end{equation}
where the terms represent the electronic kinetic energy, the electron-nucleus Coulomb attraction, and the electron-electron Coulomb repulsion, respectively.
\par To enforce the intrinsic antisymmetry of fermions, the $M$-particle Hilbert space is constructed as the $M$-th exterior power of the single-particle space, denoted as $\mathcal{H}^{(M)} = \bigwedge^M \mathcal{H}$. Assuming a finite-dimensional basis of $K$ orbitals, the fermionic Fock space $\mathcal{F}$ is defined as the direct sum of these $M$-particle sectors:$$ \mathcal{F} = \bigoplus_{M=0}^K \mathcal{H}^{(M)}, $$which is structurally isomorphic to $\mathbb{C}^{2^K}$. A basis state in $\mathcal{F}$ can be represented by the occupation number vector $|s_1, \dots, s_K\rangle$, where $s_i \in \{0, 1\}$ indicates the occupancy of the $i$-th orbital $\phi_i$. Mathematically, this corresponds directly to the normalized exterior product (the Slater determinant):
$$ |s_1, \dots, s_K\rangle = \frac{1}{\sqrt{M!}} \bigwedge_{i=1}^K \phi_i^{s_i}, $$
where $M = \sum_{i=1}^K s_i$ is the total number of particles.
\par To navigate this space algebraically, we introduce the creation and annihilation operators, $\hat{a}_p^\dagger$ and $\hat{a}_p$. Their action on the occupation basis naturally incorporates the requisite fermionic phase factor:
$$ \hat{a}_p^\dagger |s_1, \dots, s_K\rangle = (-1)^{\sum_{i=1}^{p-1} s_i} (1 - s_p) |s_1, \dots, 1-s_p, \dots, s_K\rangle, $$
$$ \hat{a}_p |s_1, \dots, s_K\rangle = (-1)^{\sum_{i=1}^{p-1} s_i} s_p |s_1, \dots, 1-s_p, \dots, s_K\rangle. $$
The number operator for the $p$-th orbital is given by $\hat{n}_p = \hat{a}_p^\dagger \hat{a}_p$, and the total number operator is $\hat{n} = \sum_p \hat{n}_p$. In many-body methods, electron correlation is often parameterized through excitations, where particles are annihilated in occupied orbitals $\{i_q\}$ and created in virtual orbitals $\{a_p\}$. A $k$-th order excitation operator is thus defined as:$$ \hat{X}_{i_1, \dots, i_k}^{a_1, \dots, a_k} = \prod_{p=1}^k \hat{a}_{a_p}^\dagger \prod_{q=1}^k \hat{a}_{i_q}. $$Under this second quantization framework, the coordinate-based Hamiltonian from Eq.~\eqref{equ-Hamiltonian} is elegantly mapped into an algebraic operator on the Fock space $\mathcal{F}$:$$ \hat{H} = \sum_{p,q} h_{p,q} \hat{a}_p^\dagger \hat{a}_q + \frac{1}{2} \sum_{p,q,r,s} v_{p,q,r,s} \hat{a}_p^\dagger \hat{a}_q^\dagger \hat{a}_s \hat{a}_r, $$where $h_{p,q}$ and $v_{p,q,r,s}$ denote the one-body and two-body interaction integrals, respectively.

\section{Low-rank approximation of MP2 tensor}
\begin{figure}
    \centering
    \includegraphics[width=\linewidth]{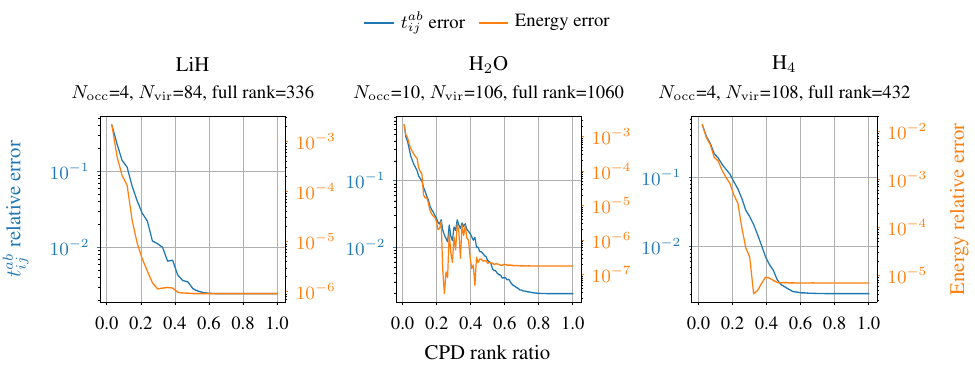}
    \caption{Compressibility of the MP2 doubles amplitude tensor $t_{ij}^{ab}$ in the cc-pVTZ basis~\cite{dunning1989gaussian}, with density fitting performed using the cc-pVTZ-RI auxiliary basis~\cite{weigend2002efficient}. The relative error of the amplitudes $t_{ij}^{ab}$ and the MP2 energy error are plotted as functions of the retained CPD rank ratio. $\mathrm{LiH},\mathrm{H_2O}$ are in equilibrium geometry, and $\mathrm{H_4}$ is in square with side length 2 Bohr.}
    \label{fig:DF_Laplace_CPD}
\end{figure}

We performed the same experiment as in Sec.~\ref{sec:lowrank}, using the same density-fitted and Laplace-factorized amplitudes, but instead of truncating the SVD of $D$ we refit the CP decomposition at each rank $R$. The results are shown in Fig.~\ref{fig:DF_Laplace_CPD}.

\section{Imaginary-time evolution on coupled-cluster manifold}
\label{app:ImagTimEval}

\par In quantum chemistry, solving the ground state and its energy of  the stationary Schrödinger equation $\hat{H}\ket{\psi_k}=E_k\ket{\psi_k}(E_0< E_1\leq\dots)$  is one of the core problems.
\par Imaginary-time evolution is a direct way to obtain the ground state as
\begin{equation}
\lim_{\tau\to+\infty} \frac{\mathrm{e}^{-\tau\hat{H}}\ket{\phi_0}}{\sqrt{\braket{\phi_0|\mathrm{e}^{-2\tau\hat{H}}|\phi_0}}}=\ket{\psi_0},\qquad\forall \braket{\phi_0|\psi_0}\not=0.
\end{equation}
To approximate imaginary-time evolution within the CCSD manifold, we employ an alternating evolution-and-projection scheme with a small time step $\Delta\tau$ ($\Delta\tau = 0.05$ in our settings), and for HF initialization, $\ket{\Phi^\prime_0}=\ket{\phi_0}$:
\begin{alignat}{2}
  &\text{Evolution Step:} \; && \ket{\Phi_k} = \pi_{\Delta\tau}(\ket{\Phi^{\prime}_{k-1}})=\frac{1}{c^{(k)}_0}(I-\Delta\tau\hat{H})\ket{\Phi_{k-1}^{\prime}}, \\
  &\text{Projection Step:} \; && \ket{\Phi^{\prime}_k} = \mathcal{P}_{CC}(\ket{\Phi_k})=\mathrm{e}^{\hat{T}^{(k)}}\ket{\phi_0}.
\end{alignat}
Since imaginary-time evolution is non-unitary, intermediate normalization is introduced at each step of the evolution to prevent the norm from diverging.

\par Under the MO basis, the vector coefficients tensor of the one-step evolved Hartree-Fock state can be approximately expressed using the ERI (Electron Repulsion Integrals) tensor, which can be compressed using our tensor approximation strategy in Sec.~\ref{sec:low-rank}. Assume our Hamiltonian $\hat{H}=\hat{F}+\hat{W}$, and we want to express the coefficients of $\mathrm{e}^{-\Delta\tau\hat{H}}\ket{\phi_0}$,
\par Apply the first-order approximation of the operator exponential
\begin{equation}
    \mathrm{e}^{-\Delta\tau\hat{H}}\ket{\phi_0}   \approx(\hat{I} - \Delta\tau  \hat{H})\ket{\phi_0}.
\end{equation}
The reference amplitude $c_0$ can be expressed as
\begin{equation}
\begin{aligned}
    c_0 = \braket{\phi_0|\hat{I}-\Delta\tau \hat{H}|\phi_0}= 1 - \Delta\tau E_{HF} = 1-\Delta\tau\left( \sum_{i\in occ}h_{ii}+\frac{1}{2}\sum_{i,j\in occ}\braket{ij||ij}\right),
\end{aligned}
\end{equation}
where $h_{ij}$ is the one-electron integral and $\braket{pq||rs} = \braket{pq|rs} - \braket{pq|sr}$ represents the antisymmetrized two-body integral in physicist's notation.
\par By Brillouin's theorem, first-order excitation contributes zero to the energy and thus
\begin{equation}
\begin{aligned}
    c_i^a = \braket{\phi_i^a|\hat{I}-\Delta\tau \hat{H}|\phi_0}= \braket{\phi_i^a|\phi_0}-\Delta\tau \braket{\phi_i^a|\hat{H}|\phi_0}= 0.
\end{aligned}
\end{equation}
\par As for the second-order excitations, we have
\begin{equation}
\begin{aligned}
    c_{ij}^{ab}=\braket{\phi_{ij}^{ab}|\hat{I}-\Delta\tau \hat{H}|\phi_0}= -\Delta\tau \braket{ab||ij}.
\end{aligned}
\end{equation}
\par Storing the electron repulsion integrals (ERIs) $\braket{ia||jb}$ requires $O(K^4)$ memory, while transforming them from the AO basis to the MO basis has a computational cost of $O(K^5)$ \cite{vahtras1993integral}. These costs can be reduced to $O(K^3)$ and $O(K^4)$, respectively, by using the density fitting method \cites{vahtras1993integral,weigend2002fully}.
\par To introduce the density fitting approximation, it is more convenient to switch to the chemist's notation for two-electron integrals. The relationship between the physicist's notation $\braket{\mu\lambda|\nu\sigma}$ and the chemist's notation $(\mu\nu|\lambda\sigma)$ involves a permutation of indices, grouping the same electron coordinate on each side of the vertical bar:
\begin{equation}
    \braket{\mu\lambda|\nu\sigma} = (\mu\nu|\lambda\sigma).
\end{equation}
\par The density fitting method provides a way to approximate ERIs as the contraction of a 3-index tensor:
\begin{equation}
    (\mu\nu|\lambda\sigma) \approx \sum_P L^{P}_{\mu\nu}(L^{P}_{\lambda\sigma})^*,
\end{equation}
where $P$ is the index for the auxiliary basis. Then, the canonical polyadic decomposition (CPD) is performed on the 3-index tensor
\begin{equation}
    L_{\mu\nu}^P\approx \sum_r A_{\mu r}B_{\nu r}C_{Pr}.
\end{equation}
If we denote
\begin{equation}
\begin{aligned}
    D_{rs} = \sum_P C_{Pr}(C_{Ps})^*,\qquad\Lambda_{\mu\nu}^{r}=A_{\mu r}B_{\nu r},
\end{aligned}
\end{equation}
the target antisymmetrized ERIs needed for the vector coefficients can be derived by converting the physicist's notation to the chemist's notation, and then substituting the tensor decomposition:
\begin{equation}
\begin{aligned}
    \braket{\mu\lambda||\nu\sigma} &= \braket{\mu\lambda|\nu\sigma} - \braket{\mu\lambda|\sigma\nu}\\
    &= (\mu\nu|\lambda\sigma) - (\mu\sigma|\lambda\nu)\\
    &= \sum_{r,s}(\Lambda_{\mu\nu}^{r} D_{rs} (\Lambda_{\lambda\sigma}^{s})^* - \Lambda_{\mu\sigma}^{r} D_{rs} (\Lambda_{\lambda\nu}^{s})^*).
\end{aligned}
\end{equation}

\section{Unweighted $L^2$ fitting}
\label{app:L2-error}
We complement the experiments in Sec.~\ref{sec:results} with unweighted fitting using Eq.~\eqref{eq:rank-four-loss} and global $L^2$ error measures. For the target $w_\star$ and approximation $w$, both with reference coefficient equal to one, we define
\begin{equation}
    e_{L^2}=\|w-w_\star\|_2,
    \qquad
    e_{L^2,\mathrm{rel}}=\frac{\|w-w_\star\|_2}{\|w_\star\|_2}.
    \label{eq:appendix-L2-errors}
\end{equation}

\begin{figure}[ht!]
    \centering
    \includegraphics[width=\linewidth]{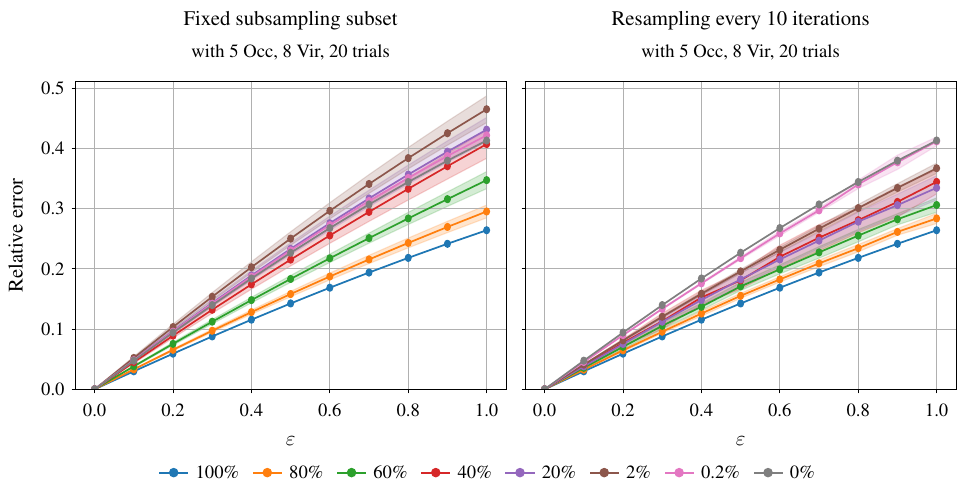}
    \caption{Relative $L^2$ error for unweighted fitting with fixed sampling (left) and periodic resampling (right), using 5 occupied and 8 virtual orbitals. The resampled fits draw a new sample every 10 BFGS iterations, with the step length multiplied by $0.994$ after every ten samples, and stop under the same criterion after at most 8000 samples. No sampling compensation is applied. Curves and shading show the mean and one sample standard deviation over 20 trials. The $0\%$ reference fits singles and doubles only; $100\%$ includes all residuals through rank four.}
    \label{fig:L2-static-sampling}
\end{figure}

\begin{figure}[ht!]
    \centering
    \includegraphics[width=0.6\linewidth]{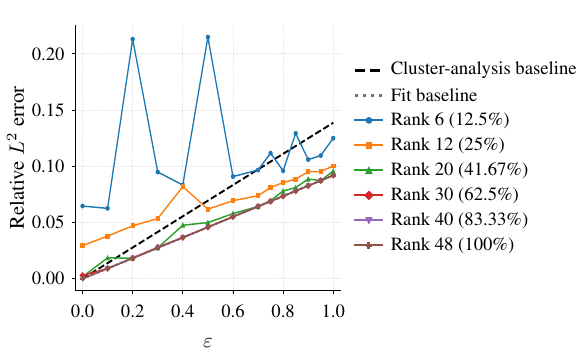}
    \caption{Relative $L^2$ error for unweighted low-rank fitting of the H$_4$ excited state (6-31G basis). Rank percentages are relative to the full rank $R=48$. ``Cluster-analysis baseline'' denotes the projection at $0\%$ sampling, and ``Fit baseline'' denotes the full SDTQ fit at $100\%$ sampling.}
    \label{fig:L2-static-lowrank}
\end{figure}

Figure~\ref{fig:L2-static-sampling} revisits the target in Eq.~\eqref{eq:StabilityTargetState}. Small fixed subsets can give larger errors than the $0\%$ reference, while periodic resampling brings the nonzero sampling curves closer to the full fit. No sampling compensation is applied in this experiment. Figure~\ref{fig:L2-static-lowrank} shows the corresponding low-rank approximation of the H$_4$ excited state target defined in Eq.~\eqref{eq:StabilityTargetState2}. The larger ranks closely follow the unrestricted fit, whereas small ranks exhibit larger errors and optimization outliers.

\begin{figure}[ht!]
    \centering
    \setlength{\abovecaptionskip}{4pt}
    \includegraphics[width=\linewidth]{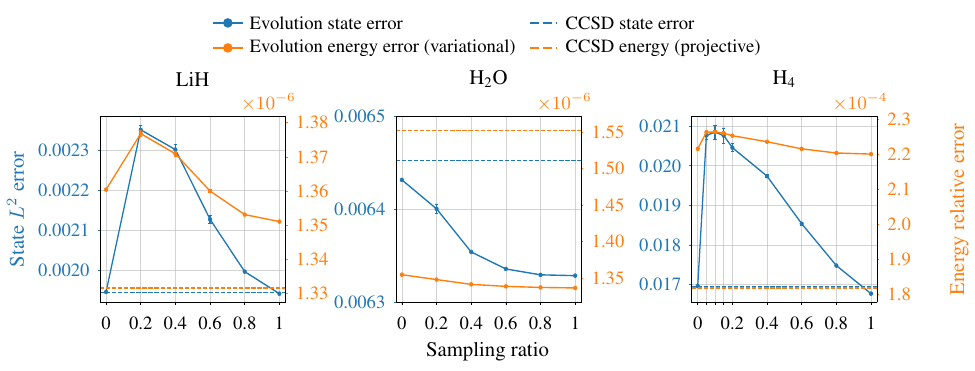}
    \caption{Absolute $L^2$ state error and relative energy error for unweighted projected evolution with sampling compensation for LiH (STO-3G basis), H$_2$O (STO-3G basis), and H$_4$ (6-31G basis). For sampling ratios strictly between zero and one, markers and error bars give the mean and sample standard deviation over three sampling seeds. Dashed lines are conventional CCSD references; $0\%$ points use cluster-analysis projection.}
    \label{fig:L2-sampled-evolution}
\end{figure}

Figure~\ref{fig:L2-sampled-evolution} examines unweighted projected evolution using global absolute $L^2$ error. For LiH and H$_4$, small nonzero sampling ratios increase the error by about $20\%$, while higher ratios reduce it; the $100\%$ result lies slightly below the $0\%$ result. For H$_2$O, every nonzero ratio lowers the error slightly, by up to $1.6\%$. The energies differ from the cluster-analysis values by at most $0.01$~mHa. Evolution energies are variational; conventional CCSD references use projective energies.

\begin{figure}[ht!]
    \centering
    \setlength{\abovecaptionskip}{4pt}
    \includegraphics[width=\linewidth]{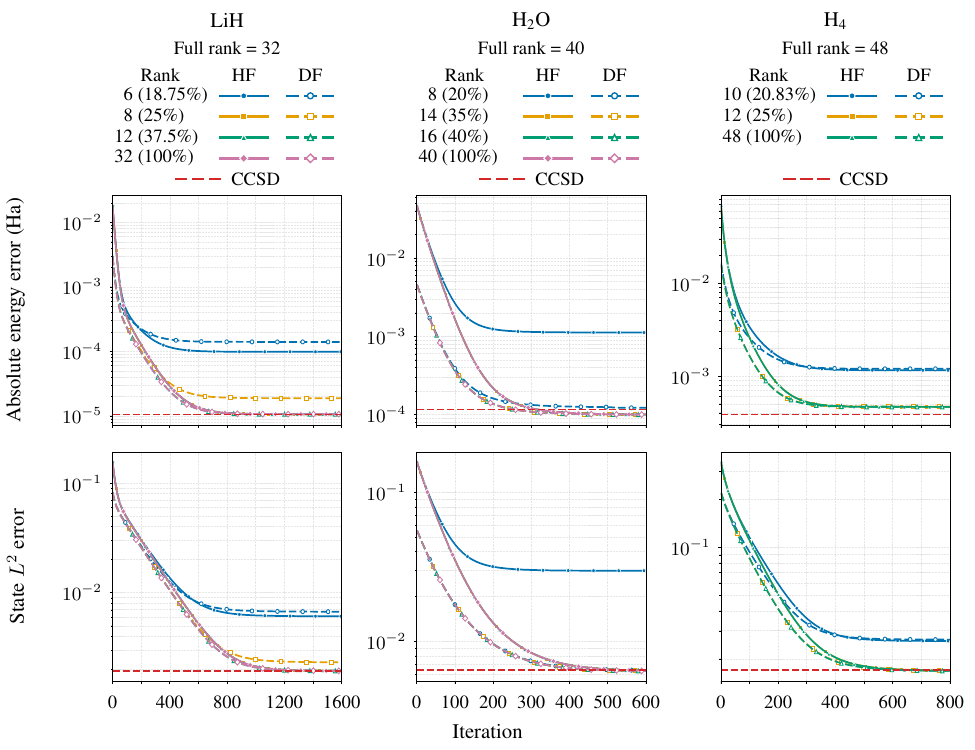}
    \caption{Low-rank evolution with unweighted fitting and no subsampling for LiH (STO-3G basis), H$_2$O (STO-3G basis), and H$_4$ (6-31G basis). Upper panels show absolute variational energy errors in Hartree; lower panels show global absolute $L^2$ state errors. Solid/dashed curves use HF/DF initialization. Red dashed lines show conventional CCSD reference errors.}
    \label{fig:L2-lowrank-evolution}
\end{figure}

\begin{figure}[ht!]
    \centering
    \includegraphics[width=\linewidth]{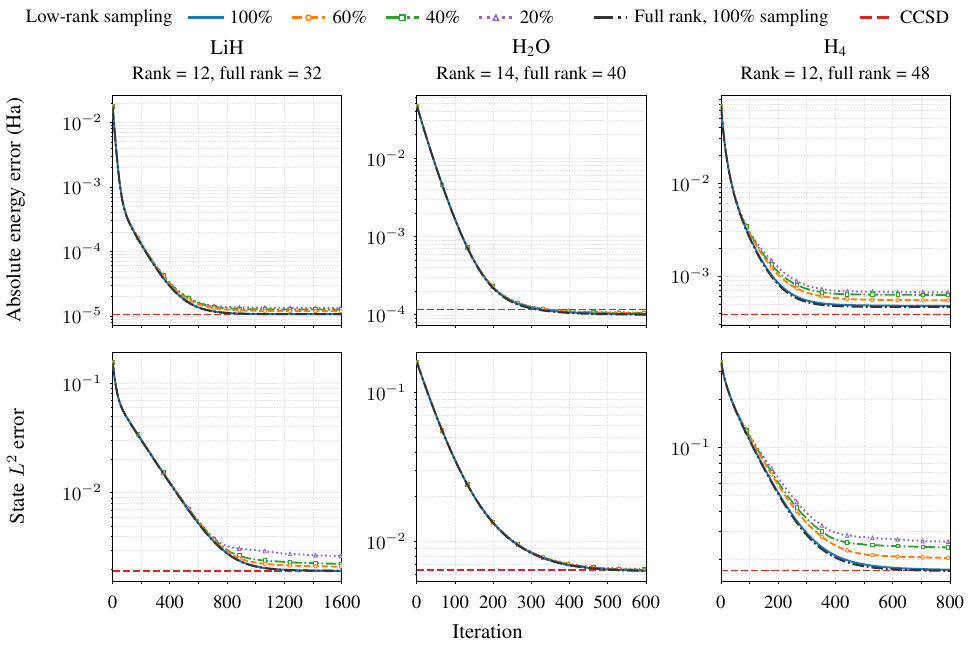}
    \caption{Unweighted low-rank evolution with HF initialization and $M_q/m_q$ sampling compensation for LiH (STO-3G basis), H$_2$O (STO-3G basis), and H$_4$ (6-31G basis). Colored curves use ranks $12$, $14$, and $12$ for LiH, H$_2$O, and H$_4$; black dash-dotted curves use full rank and $100\%$ sampling. Red lines are CCSD reference errors.}
    \label{fig:L2-combined-evolution}
\end{figure}

Figures~\ref{fig:L2-lowrank-evolution} and~\ref{fig:L2-combined-evolution} report global absolute $L^2$ errors throughout unweighted low-rank imaginary-time evolution. The former compares retained ranks and HF/DF initialization without subsampling; the latter combines low-rank amplitudes with compensated residual sampling. Both use variational energies for the evolution and projective energies for the conventional CCSD references.

\end{document}